\documentclass[12pt]{amsart}
\usepackage{amsmath,amssymb,amsthm,mathtools}
\usepackage[margin=2.5cm]{geometry}
\usepackage{xcolor}
\usepackage[colorlinks=true,citecolor=blue,linkcolor=blue,urlcolor=blue]{hyperref}

\theoremstyle{plain}
\newtheorem{theorem}{Theorem}[section]
\newtheorem{lemma}[theorem]{Lemma}
\newtheorem{prop}[theorem]{Proposition}
\newtheorem{cor}[theorem]{Corollary}

\theoremstyle{definition}
\newtheorem{defn}[theorem]{Definition}
\newtheorem{ex}[theorem]{Example}

\theoremstyle{remark}
\newtheorem{remark}[theorem]{Remark}

\newcommand{\hmex}{\operatorname{hmex}}
\newcommand{\mex}{\operatorname{mex}}

\begin{document}
	
	\title[The hook mex and the minimal core order]{The minimal excludant of hook lengths and the minimal core order of a partition}
	
	\author{Hal\.{ı}me \"{O}mr\"{u}uzun Seyrek}
	\address{Hal\.{ı}me \"{O}mr\"{u}uzun Seyrek, B\.{ı}run\.{ı} University,  Department of Software Development, \newline  \.{I}stanbul, T\"urk\.{ı}ye}
	\email{hseyrek@biruni.edu.tr}
	
	\begin{abstract}
		For a partition $\lambda$ let $\hmex(\lambda)$ be the smallest positive integer
		that is not a hook length of $\lambda$. Equivalently, $\hmex(\lambda)$ is the
		smallest $t$ for which $\lambda$ is a $t$-core. We give an exact generating
		function for the number $H_k(n)$ of partitions of $n$ with $\hmex(\lambda)=k$,
		as a finite signed combination of $g$-core generating functions ($g\mid k$)
		with polynomial coefficients coming from simultaneous cores. For a prime $p$ we
		show, using the Olsson--Stanton bound on the size of simultaneous cores, that $H_p(n)=c_p(n)$, the number of $p$-cores of $n$, for all
		$n>p(p-2)(p^2-1)/24$, and that this bound is sharp. For composite $k$, in contrast, the
		equality $H_k(n)=c_k(n)$ fails infinitely often. Finally, we show that for
		$n\ge3d+3$ the number of partitions of $n$ with $\hmex(\lambda)=n+1-d$ is
		$2\,(p(d)-p(d-1))$, twice the number of partitions of $d$ with no part equal
		to $1$, and that this bound on $n$ is sharp.
	\end{abstract}
	
	\maketitle
	
	\section{Introduction}
	
	The \emph{minimal excludant} (mex) of a set of positive integers is its smallest
	missing element. For a partition $\lambda$, $\mex(\lambda)$ is the smallest
	positive integer that is not a part. This statistic was studied by Grabner and
	Knopfmacher \cite{GK} as the ``smallest gap'' and popularised by Andrews and
	Newman \cite{AN19}, who showed that $\sum_{\lambda\vdash n}\mex(\lambda)$
	equals the number of partitions of $n$ into distinct parts of two colours (an
	identity already obtained in \cite[(4.2)]{GK}; a bijective proof is given in
	\cite{BM21}). Since then the mex has been generalised to arithmetic
	progressions \cite{AN}, with parity results in \cite{dSS}, connected with Dyson's crank \cite{HSS}, extended
	to partitions into distinct parts \cite{KBEM} and to overpartitions \cite{AD},
	and generalised to least $r$-gaps \cite{BM20}.
	
	All of these variants apply the mex to the parts of a partition. In this paper
	we apply it to the other fundamental multiset attached to a Young diagram, its
	\emph{hook lengths}, and set
	\[
	\hmex(\lambda):=\min\{k\ge1:\ k \text{ is not a hook length of }\lambda\}.
	\]
	Because a partition is a $t$-core precisely when it has no hook of length $t$,
	$\hmex(\lambda)$ is the smallest $t$ for which $\lambda$ is a $t$-core
	(Lemma~\ref{lem:core}). The hook mex therefore places the classical theory of
	$t$-cores \cite{GO,Anderson,OS} in a mex-type framework. Connections between hook
	lengths and the mex have recently appeared from a different direction in work on
	fixed points of the sequence of first-column hook lengths \cite{CHHK}, extended
	to arbitrary columns in \cite{Cut}, and partitions with prescribed $s$- and
	$t$-cores were studied in \cite{Fayers}. Partitions whose hook set is an
	initial segment $\{1,\dots,m\}$, that is, whose largest hook length is $\hmex(\lambda)-1$,
	were related to numerical sets by Keith and Nath \cite{KN}, who also raised the
	question of partitions whose hook set contains prescribed values. None of these
	works considers the statistic $\hmex$. To the best of our knowledge, the statistic $\hmex$ has not
	been studied before.
	
	Let $H_k(n)$ be the number of partitions of $n$ with $\hmex(\lambda)=k$, and let $c_t(n)$
	be the number of $t$-core partitions of $n$, i.e., partitions of $n$ having no hook
	length divisible by $t$. Our main results are as follows.
	
	\begin{itemize}
		\item \textbf{Exact generating function} (Theorem~\ref{thm:exact}). For every $k$,
		$\sum_nH_k(n)q^n$ is a finite signed sum of terms
		$C_g(q)P(q^g)^g$, where $C_g$ is the $g$-core generating function, $g$ runs
		over divisors of $k$, and $P$ are generating polynomials of simultaneous
		cores. The proof combines inclusion--exclusion with the $g$-quotient.
		Grouping the terms by $g$ shows that $H_k(n)-c_k(n)$ is a finite linear
		combination of values of $c_g$ for proper divisors $g$ of $k$
		(Corollary~\ref{cor:group}).
		\item \textbf{Primes} (Theorem~\ref{thm:prime}). For a prime $p$,
		$H_p(n)=c_p(n)$ for all $n>p(p-2)(p^2-1)/24$, and this bound is sharp; this
		follows from the Olsson--Stanton bound on the size of simultaneous cores
		\cite{OS}. Conversely, for composite $k$ the equality fails infinitely often
		(Corollary~\ref{cor:primechar}).
		\item \textbf{The top of the distribution} (Theorem~\ref{thm:tail}). For
		$n\ge3d+3$, $H_{n+1-d}(n)=2\,(p(d)-p(d-1))$, twice the number of partitions
		of $d$ with no part equal to $1$; the bound $3d+3$ is sharp.
	\end{itemize}
	
	Section~2 collects basic properties, Section~3 recalls the standard tools
	($\beta$-sets, the $g$-quotient and simultaneous cores) and proves the exact formula,
	Section~4 treats primes, Section~5 the top of the distribution, and Section~6
	concludes.
	
	\section{Definition and first properties}
	
	A partition $\lambda=(\lambda_1,\lambda_2,\dots,\lambda_\ell)$ of $n$ is written with
	its parts in weakly decreasing order, $\lambda_1\ge\lambda_2\ge\dots\ge\lambda_\ell>0$;
	we write $\ell=\ell(\lambda)$ for the number of parts, $\lambda'$ for the conjugate
	partition, and identify $\lambda$ with its Young diagram
	$\{(i,j):\ 1\le i\le\ell,\ 1\le j\le\lambda_i\}$. We write $\varnothing$ for the
	empty partition (of $0$). The hook length of the cell
	$(i,j)$ is $h_{i,j}(\lambda)=\lambda_i-j+\lambda'_j-i+1$.
	
	For a partition $\lambda$ let $\mathcal H(\lambda)$ be its set of hook lengths and put
	\[
	\hmex(\lambda):=\min\{k\geq1:\ k\notin\mathcal H(\lambda)\}.
	\]
	Thus $\hmex(\varnothing)=1$ and $\hmex(\lambda)\geq2$ for $\lambda\neq\varnothing$.
	Since conjugation preserves hook lengths, $\hmex(\lambda')=\hmex(\lambda)$.
	
	\begin{lemma}\label{lem:core}
		For every partition $\lambda$,
		\[
		\hmex(\lambda)=\min\{t\ge 1:\ \lambda \text{ is a $t$-core}\}.
		\]
		In particular, $\hmex(\lambda)=k$ if and only if $\lambda$ is a $k$-core but not a
		$j$-core for any $1\le j<k$.
	\end{lemma}
	
	Lemma~\ref{lem:core} is a reformulation of the classical fact that a partition
	is a $t$-core if and only if it has no hook of length $t$ (see
	\cite[\S2.7]{JK}); we include the short proof for completeness.
	
	\begin{proof}
		Fix $N\ge \ell(\lambda)$, set $\lambda_i=0$ for $i>\ell(\lambda)$, and let
		\[
		Y=\{\lambda_i-i+N:\ 1\le i\le N\},
		\]
		a set of $N$ distinct nonnegative integers, since
		$\lambda_i-i+N>\lambda_{i+1}-(i+1)+N$ and $\lambda_N\ge0$ (a $\beta$-set of $\lambda$). It is well
		known (see \cite[Lemma~2.2]{OS}) that, for $h\ge1$,
		$\lambda$ has a hook of length $h$ if and only if there is some $x\in Y$ with
		$x-h\ge0$ and $x-h\notin Y$.
		
		We claim that, for every $t\ge 1$, $\lambda$ has a hook length divisible by $t$ if
		and only if $t\in\mathcal H(\lambda)$. One direction is trivial. Conversely, suppose
		$\lambda$ has a hook of length $mt$ with $m\ge 1$. Then there is $x\in Y$ with
		$x-mt\ge 0$ and $x-mt\notin Y$. In the sequence $x,\,x-t,\,\dots,\,x-mt$ of
		nonnegative integers the first term lies in $Y$ and the last does not, so there is
		an index $0\le i<m$ with $x-it\in Y$ and $x-(i+1)t\notin Y$. Their difference $t$ is
		therefore a hook length of $\lambda$.
		
		Consequently, $\lambda$ is a $t$-core if and only if $t\notin\mathcal H(\lambda)$.
		Since every hook length is at most $\lambda_1+\ell(\lambda)-1$, the set
		$\{t\ge1:\ \lambda \text{ is a $t$-core}\}$ is nonempty, and its minimum is the
		smallest positive integer not in $\mathcal H(\lambda)$, namely $\hmex(\lambda)$.
		The final assertion follows immediately.
	\end{proof}
	
	For $k\geq1$ let $H_k(n)$ be the number of partitions of $n$ with
	$\hmex=k$, and let $c_t(n)$ be the number of $t$-cores of $n$, with
	\[
	C_t(q):=\sum_{n\geq0}c_t(n)q^n=\frac{(q^t;q^t)_\infty^t}{(q;q)_\infty}.
	\]
	This classical formula follows from the $t$-core/$t$-quotient bijection
	recalled in \S3.2; see, e.g., \cite{GKS}.
	
	\begin{prop}\label{prop:min}
		Let $k\geq3$. Then $H_k(n)=0$ for $n<k-1$, and $H_k(k-1)=2$, the two partitions
		being $(k-1)$ and $(1^{k-1})$.
	\end{prop}
	
	\begin{proof}
		Let $\lambda\vdash n$ with $\hmex(\lambda)=k$. Then $k-1\in\mathcal H(\lambda)$.
		For every cell, $\lambda_i\le\lambda_1$, $\lambda'_j\le\lambda'_1$ and $i,j\ge1$, so
		$h_{i,j}(\lambda)\le h_{1,1}(\lambda)=\lambda_1+\lambda'_1-1$; hence
		$k-1\le h_{1,1}(\lambda)$. The hook of $(1,1)$ consists of $h_{1,1}(\lambda)$
		distinct cells of $\lambda$, so $h_{1,1}(\lambda)\le n$. Thus $n\ge k-1$, which
		proves $H_k(n)=0$ for $n<k-1$.
		
		Now let $n=k-1$. Then $h_{1,1}(\lambda)=n$, so every cell of $\lambda$ lies in
		the first row or the first column, i.e.\ $\lambda=(a,1^b)$ with $a\ge1$,
		$b\ge0$ and $a+b=k-1$. The cell $(1,1)$ has hook length $k-1$, the cells
		$(1,j)$ with $2\le j\le a$ have hook lengths $a-j+1$, and the cells $(i,1)$ with
		$2\le i\le b+1$ have hook lengths $b-i+2$. Hence
		\[
		\mathcal H(\lambda)=\{k-1\}\cup\{1,\dots,a-1\}\cup\{1,\dots,b\}.
		\]
		If $a\ge2$ and $b\ge1$, then $a-1\le k-3$ and $b\le k-3$, so
		$k-2\notin\mathcal H(\lambda)$ and $\hmex(\lambda)\le k-2$. If $b=0$ or $a=1$,
		that is, $\lambda=(k-1)$ or $\lambda=(1^{k-1})$, then
		$\mathcal H(\lambda)=\{1,\dots,k-1\}$ and $\hmex(\lambda)=k$. These two
		partitions are distinct since $k-1\ge2$, so $H_k(k-1)=2$.
	\end{proof}
	
	\section{The exact generating function}
	
	\subsection{$\beta$-sets}
	Throughout, $\ell=\ell(\lambda)$ is the number of \emph{positive} parts of
	$\lambda$; we never add zero parts. For $S\subseteq\mathbb Z$ and $c\in\mathbb Z$ we write
	$S+c=\{s+c:\ s\in S\}$. Let
	$X(\lambda)=\{h_{1,1}(\lambda)>h_{2,1}(\lambda)>\dots>h_{\ell,1}(\lambda)\}$
	be its set of first-column hook lengths, $h_{i,1}=\lambda_i+\ell-i$, and put
	$B(\lambda)=X(\lambda)\cup\{-1,-2,-3,\dots\}$. The map $\lambda\mapsto X(\lambda)$
	is a bijection from partitions onto finite subsets of $\mathbb Z_{>0}$, with
	inverse $\lambda_i=x_i-(\ell-i)$ for $X=\{x_1>\dots>x_\ell\}$, and
	$|\lambda|=\sum_{x\in X}x-\binom{\ell}{2}$ \cite[Lemma~2.1]{OS}. The hook lengths of $\lambda$ are
	exactly the differences $x-y$ with $x\in B(\lambda)$, $y\in\mathbb Z\setminus
	B(\lambda)$, $y<x$, each cell corresponding to exactly one such pair
	\cite[\S2.7]{JK}. Writing $\lambda_i=0$ for $i>\ell$, we have
	$B(\lambda)=M(\lambda)+\ell$, where
	\[
	M(\lambda):=\{\lambda_i-i:\ i\ge1\}
	\]
	is the (charge $0$) Maya diagram of $\lambda$. Since the description of hooks
	is invariant under translation, the hook lengths of $\lambda$ are also the
	differences $x-y$ with $x\in M(\lambda)$, $y\notin M(\lambda)$, $y<x$; we use
	$X(\lambda)$ and $B(\lambda)$ for statements about first-column hooks and
	$M(\lambda)$ for the $g$-quotient, where a canonical normalisation is needed.
	
	Recall that $\lambda$ is a \emph{$t$-core} if no hook length of $\lambda$ is
	divisible by $t$. The following characterisation is standard (see
	\cite[\S2.7]{JK} and \cite[\S2]{Fayers}); we include a proof for completeness.
	
	\begin{lemma}\label{lem:tcore}
		For $t\ge1$ the following are equivalent:
		\textup{(i)} $\lambda$ is a $t$-core;
		\textup{(ii)} $\lambda$ has no hook of length $t$;
		\textup{(iii)} $x\in B(\lambda)\Rightarrow x-t\in B(\lambda)$;
		\textup{(iv)} $t\notin X(\lambda)$, and if $x\in X(\lambda)$ and $x>t$, then
		$x-t\in X(\lambda)$.
	\end{lemma}
	
	\begin{proof}
		Write $B=B(\lambda)$ and $X=X(\lambda)$. By the description of hooks in
		\S3.1, a hook of length $h\ge1$ is a pair $x\in B$, $x-h\notin B$; since $B$
		contains every negative integer, necessarily $0\le x-h<x$.
		
		(i)$\Leftrightarrow$(ii) was shown in the proof of Lemma~\ref{lem:core}.
		
		(ii)$\Leftrightarrow$(iii). By the description of hooks above, $\lambda$ has a
		hook of length $t$ if and only if there is some $x\in B$ with $x-t\notin B$.
		Hence (ii) says exactly that $x-t\in B$ for every $x\in B$, which is (iii).
		
		(iii)$\Leftrightarrow$(iv). Recall that $B=X\cup\mathbb Z_{<0}$ with
		$X\subseteq\mathbb Z_{>0}$; in particular $0\notin B$, and the positive elements
		of $B$ are exactly the elements of $X$.
		
		\emph{(iii)$\Rightarrow$(iv).} Assume (iii). If $t\in X$, then $t\in B$, so by
		(iii) $t-t=0\in B$, which is false; hence $t\notin X$. Now let $x\in X$ with
		$x>t$. Then $x\in B$, so $x-t\in B$ by (iii); since $x-t>0$, this gives
		$x-t\in X$.
		
		\emph{(iv)$\Rightarrow$(iii).} Assume (iv) and let $x\in B$; we show
		$x-t\in B$. If $x<t$, then $x-t<0$, so $x-t\in B$. The case $x=t$ cannot
		occur: $t>0$, so $t\in B$ would mean $t\in X$, contradicting $t\notin X$. If
		$x>t$, then $x>0$, so $x\in X$, and (iv) gives $x-t\in X\subseteq B$.
	\end{proof}
	
	\subsection{The $g$-quotient}
	The material of this subsection (Maya diagrams, charge, the $g$-core and the
	$g$-quotient, and Lemma~\ref{lem:quot}) is standard; see \cite[\S2.7]{JK}. For
	$\beta$-sets and cores in the present normalisation see also \cite[\S2]{Fayers}.
	We recall it in the normalisation used below and include proofs for completeness.
	
	\emph{Maya diagrams and charge.} A \emph{Maya diagram} is a set
	$S\subseteq\mathbb Z$ such that, for some integer $N\ge0$, every integer $<-N$
	lies in $S$, and $S$ contains only finitely many nonnegative integers. Its
	\emph{charge} is
	\[
	\operatorname{ch}(S):=\#\{s\in S:\ s\ge0\}-\#\{s<0:\ s\notin S\};
	\]
	both numbers are finite. For example, $M(\varnothing)=\{-1,-2,-3,\dots\}$ has
	charge $0$, and $M(\varnothing)+c=\{c-1,c-2,\dots\}$ has charge $c$.
	
	\begin{lemma}\label{lem:maya}
		\textup{(a)} $\operatorname{ch}(S+c)=\operatorname{ch}(S)+c$ for every Maya
		diagram $S$ and every $c\in\mathbb Z$.
		
		\textup{(b)} $\operatorname{ch}(M(\mu))=0$ for every partition $\mu$.
		
		\textup{(c)} Every Maya diagram $S$ can be written as $S=M(\mu)+c$ for a
		unique partition $\mu$ and a unique integer $c$, namely $c=\operatorname{ch}(S)$.
	\end{lemma}
	
	\begin{proof}
		(a) It suffices to take $c=1$. The nonnegative elements of $S+1$ are the
		numbers $s+1$ with $s\in S$, $s\ge-1$, so there are
		$\#\{s\in S:\ s\ge0\}+[\,-1\in S\,]$ of them. A negative integer $y$ is missing
		from $S+1$ if and only if $y-1\notin S$, so the missing negative integers of $S+1$ are the
		numbers $z+1$ with $z\le-2$, $z\notin S$; there are
		$\#\{s<0:\ s\notin S\}-[\,-1\notin S\,]$ of them. Subtracting, and using
		$[\,-1\in S\,]+[\,-1\notin S\,]=1$, gives $\operatorname{ch}(S+1)=\operatorname{ch}(S)+1$.
		
		(b) This is part of \cite[Lemma~2.1]{Fayers}, where the set
		$\{\lambda_r-r:\ r\ge1\}$ is our $M(\lambda)$: for every partition $\mu$,
		the sets $\{s\in M(\mu):\ s\ge0\}$ and $\{s<0:\ s\notin M(\mu)\}$ are
		finite and have the same size.
		
		(c) By the converse part of \cite[Lemma~2.1]{Fayers}, every Maya diagram of
		charge $0$ equals $M(\mu)$ for a unique partition $\mu$. Now let $S$ be any
		Maya diagram and put $c=\operatorname{ch}(S)$. By (a), $S-c$ has charge $0$,
		so $S-c=M(\mu)$ for a unique $\mu$, that is, $S=M(\mu)+c$. Conversely, if
		$S=M(\mu')+c'$, then $\operatorname{ch}(S)=c'$ by (a) and (b), so $c'=c$, and
		$M(\mu')=S-c=M(\mu)$ gives $\mu'=\mu$.
	\end{proof}
	
	\emph{Runners.} Fix an integer $g\ge1$ and let $M=M(\lambda)$. Every integer
	$x$ can be written uniquely as $x=gm+r$ with $m\in\mathbb Z$ and
	$0\le r<g$. For each $r$ put
	\[
	M_r:=\{m\in\mathbb Z:\ gm+r\in M\},
	\]
	the \emph{$r$-th runner} of $M$. Each $M_r$ is again a Maya diagram. Moreover,
	since $0\le r<g$, we have $gm+r\ge0$ if and only if $m\ge0$. Hence each
	nonnegative element $gm+r$ of $M$ corresponds to exactly one nonnegative element
	$m$ of exactly one runner $M_r$, and each negative integer $gm+r\notin M$
	corresponds to exactly one negative integer $m\notin M_r$ of exactly one runner.
	Counting both kinds of integers runner by runner therefore gives
	\begin{equation}\label{eq:chargesum}
		\sum_{r=0}^{g-1}\operatorname{ch}(M_r)=\operatorname{ch}(M)=0,
	\end{equation}
	where the last equality is Lemma~\ref{lem:maya}(b).
	
	\begin{defn}\label{def:quot}
		By Lemma~\ref{lem:maya}(c), for each $r$ there are a unique integer $c_r$ (the
		\emph{charge of runner $r$}) and a unique partition $\lambda^{(r)}$ with
		\[
		M_r=M(\lambda^{(r)})+c_r ,
		\]
		and $\sum_rc_r=0$ by \eqref{eq:chargesum}. The tuple
		$(\lambda^{(0)},\dots,\lambda^{(g-1)})$ is the \emph{$g$-quotient} of
		$\lambda$. The \emph{$g$-core} $\mathrm{core}_g(\lambda)$ is the partition
		whose Maya diagram has runners $M(\varnothing)+c_0,\dots,M(\varnothing)+c_{g-1}$,
		that is,
		\[
		M(\mathrm{core}_g(\lambda))=\bigcup_{r=0}^{g-1}\{gm+r:\ m\in\mathbb Z,\ m<c_r\}.
		\]
		This set is a Maya diagram of charge $\sum_rc_r=0$, so by
		Lemma~\ref{lem:maya}(c) it is indeed $M(\kappa)$ for a unique partition $\kappa$.
	\end{defn}
	
	In words: the $g$-core is obtained by pushing every bead on every runner down as
	far as possible, and the $g$-quotient records how the beads sit on each runner.
	The $g$-core depends only on the charges $c_r$. It is a $g$-core: every runner
	of $M(\kappa)$ has no gaps, so $x\in M(\kappa)$ implies $x-g\in M(\kappa)$, and
	hence $\kappa$ has no hook of length $g$.
	
	We shall use the following classical facts \cite[\S2.7]{JK} (see also \cite{GKS}):
	\[
	|\lambda|=|\mathrm{core}_g(\lambda)|+g\sum_{r=0}^{g-1}|\lambda^{(r)}|,
	\]
	and the map
	$\lambda\mapsto(\mathrm{core}_g\lambda,\lambda^{(0)},\dots,\lambda^{(g-1)})$ is a
	bijection from partitions onto pairs consisting of a $g$-core and a $g$-tuple of
	partitions. (The inverse sends $(\kappa,\mu^{(0)},\dots,\mu^{(g-1)})$ to the
	partition whose Maya diagram has runners $M(\mu^{(r)})+c_r$, where the $c_r$ are
	the runner charges of $\kappa$.) Because $M(\lambda)$ does not depend on any
	choice of the number of parts, no choice of $\ell$ is involved in these
	definitions.
	
	\begin{ex}\label{ex:quot}
		Let $\lambda=(5,2)$ and $g=3$.
		
		\emph{Step 1: the Maya diagram.} Since $\lambda=(5,2,0,0,\dots)$,
		\[
		M=\{5-1,\ 2-2,\ 0-3,\ 0-4,\ \dots\}=\{4,\,0,\,-3,\,-4,\,-5,\,\dots\}.
		\]
		The negative integers missing from $M$ are $-1$ and $-2$, and the nonnegative
		elements of $M$ are $4$ and $0$; thus $\operatorname{ch}(M)=2-2=0$, as in
		Lemma~\ref{lem:maya}(b).
		
		\emph{Step 2: the runners.} We write each integer as $x=3m+r$ with
		$0\le r\le 2$ and place it in column $r$ and row $m$, marking $x\in M$ by
		$\bullet$ and $x\notin M$ by $\circ$. Rows $m\ge2$ are empty and rows
		$m\le-2$ are full:
		\[
		\begin{array}{c|ccc}
			m & r=0 & r=1 & r=2\\ \hline
			1 & \circ\ (3) & \bullet\ (4) & \circ\ (5)\\
			0 & \bullet\ (0) & \circ\ (1) & \circ\ (2)\\
			-1 & \bullet\ (-3) & \circ\ (-2) & \circ\ (-1)\\
			-2 & \bullet\ (-6) & \bullet\ (-5) & \bullet\ (-4)\\
			\vdots & \vdots & \vdots & \vdots
		\end{array}
		\]
		Reading off the rows containing a $\bullet$ in each column gives
		\[
		M_0=\{0,-1,-2,\dots\},\quad M_1=\{1,-2,-3,\dots\},\quad M_2=\{-2,-3,\dots\}.
		\]
		
		\emph{Step 3: the charges.} Counting nonnegative elements minus missing
		negative integers in each runner,
		\[
		c_0=1-0=1,\qquad c_1=1-1=0,\qquad c_2=0-1=-1,
		\]
		and indeed $c_0+c_1+c_2=0$.
		
		\emph{Step 4: the $3$-quotient.} By Lemma~\ref{lem:maya}(c),
		$M_r-c_r=M(\lambda^{(r)})$:
		\begin{align*}
			M_0-1&=\{-1,-2,\dots\}=M(\varnothing),\\
			M_1-0&=\{1,-2,-3,\dots\}=M((2)),\\
			M_2+1&=\{-1,-2,\dots\}=M(\varnothing),
		\end{align*}
		where $M((2))=\{2-1,\,0-2,\,0-3,\dots\}$. Hence the $3$-quotient of $\lambda$ is
		$(\varnothing,(2),\varnothing)$.
		
		\emph{Step 5: the $3$-core.} Replacing each runner by
		$M(\varnothing)+c_r=\{m:\ m<c_r\}$, i.e.\ pushing all beads down, gives
		\begin{align*}
			&\{3m:\ m<1\}\cup\{3m+1:\ m<0\}\cup\{3m+2:\ m<-1\}\\
			&\qquad=\{0,-3,-6,\dots\}\cup\{-2,-5,\dots\}\cup\{-4,-7,\dots\},
		\end{align*}
		which is $\{0,-2,-3,-4,\dots\}=M((1))$. Hence $\mathrm{core}_3(\lambda)=(1)$.
		
		\emph{Step 6: check.}
		$|\lambda|=7=|(1)|+3\,(|\varnothing|+|(2)|+|\varnothing|)=1+3\cdot2$.
	\end{ex}
	
	\begin{lemma}\label{lem:quot}
		For $h\ge1$ the hooks of $\lambda$ of length $gh$ are in bijection with the
		hooks of length $h$ in $\lambda^{(0)},\dots,\lambda^{(g-1)}$. Consequently, for
		a set $U$ of positive integers, $\lambda$ is a $gu$-core for every $u\in U$ if and only if
		each $\lambda^{(r)}$ is a $u$-core for every $u\in U$.
	\end{lemma}
	
	\begin{proof}
		By translation invariance, a hook of $\lambda$ of length $gh$ is a pair
		$x\in M$, $y=x-gh\notin M$. Then $x\equiv y\pmod g$; writing $x=gm+r$,
		$y=gm'+r$ we get $m\in M_r$, $m'=m-h\notin M_r$. Since
		$M_r=M(\lambda^{(r)})+c_r$, this is (after translating by $c_r$) a hook of
		length $h$ of $\lambda^{(r)}$, and the correspondence is reversible. The
		second statement follows from the first and
		Lemma~\ref{lem:tcore}\,(i)$\Leftrightarrow$(ii).
	\end{proof}
	
	For $|U|=2$ and $\gcd(U)=1$, the second statement of Lemma~\ref{lem:quot} is
	due to Aukerman, Kane and Sze \cite{AKS}.
	
	\subsection{Simultaneous cores}
	For a finite set $U$ of positive integers with $\gcd(U)=1$ let
	$\langle U\rangle$ be the numerical semigroup it generates and
	$G(U)=\mathbb Z_{>0}\setminus\langle U\rangle$ its (finite) set of gaps. Order
	$G(U)$ by $y\preceq x$ if and only if $x-y\in\langle U\rangle$. A subset $D\subseteq G(U)$ is a
	\emph{down-set} if $x\in D$ and $y\preceq x$ imply $y\in D$. The following
	lemma is known: for a single $u$ it is due to Keith and Nath \cite{KN}, and in
	general to Amdeberhan and Leven \cite{AL} (for the form stated here, see
	\cite[Lemma~2.1]{Agg}); the finiteness statement is also due to Keith and Nath
	\cite{KN}.
	
	\begin{lemma}\label{lem:simcore}
		$\lambda$ is a $u$-core for all $u\in U$ if and only if $X(\lambda)$ is a down-set of
		$(G(U),\preceq)$. In particular there are finitely many such partitions, and
		their generating function $P_U(q)$ is a polynomial.
	\end{lemma}
	
	\begin{proof}
		The equivalence is \cite[Lemma~2.1]{Agg}. Since $\gcd(U)=1$, the semigroup
		$\langle U\rangle$ contains all sufficiently large integers, so $G(U)$ is
		finite and has only finitely many down-sets. Since $\lambda\mapsto X(\lambda)$
		is injective (\S3.1), there are only finitely many partitions that are
		$u$-cores for all $u\in U$, and $P_U(q)$ is a polynomial.
	\end{proof}
	
	\begin{theorem}\label{thm:exact}
		For every $k\geq1$,
		\[
		\sum_{n\geq0}H_k(n)q^n
		=\sum_{S\subseteq\{1,\dots,k-1\}}(-1)^{|S|}\,C_{g_S}(q)\,
		P_{T_S/g_S}\bigl(q^{g_S}\bigr)^{g_S},
		\]
		where $T_S=S\cup\{k\}$, $g_S=\gcd(T_S)$, and $P_{\{1\}}=1$.
	\end{theorem}
	
	\begin{proof}
		By Lemma~\ref{lem:core}, $\hmex(\lambda)=k$ if and only if $\lambda$ is a $k$-core and is
		not a $j$-core for any $j<k$. Inclusion--exclusion over the set $S$ of those
		$j<k$ for which $\lambda$ is a $j$-core expresses $\sum_nH_k(n)q^n$ as the
		alternating sum over $S$ of the generating functions of simultaneous
		$T_S$-cores. Write $T_S=g_SU$ with $\gcd(U)=1$. By Lemma~\ref{lem:quot},
		$\lambda$ is a $T_S$-core if and only if its $g_S$-core is arbitrary and each of the $g_S$
		components of its $g_S$-quotient is a $U$-core; by
		Lemma~\ref{lem:simcore} and $|\lambda|=|\mathrm{core}|+g_S\sum|\lambda^{(r)}|$,
		the generating function is $C_{g_S}(q)P_U(q^{g_S})^{g_S}$. For $|T_S|=2$ this
		generating function is due to Aukerman, Kane and Sze \cite{AKS}; the argument
		above applies to any finite set $T_S$.
	\end{proof}
	
	\begin{ex}\label{ex:H34}
		$P_{\{2,3\}}=1+q$ and $P_{\{3,4\}}=1+q+2q^2+q^5$, so
		$\sum_nH_3(n)q^n=C_3(q)-1-q$ and
		$\sum_nH_4(n)q^n=C_4(q)-C_2(q)-2q^2-q^5$.
	\end{ex}
	
	\begin{remark}
		Theorem~\ref{thm:exact} was checked for $2\le k\le9$, $n\le70$ against a
		direct count: since a partition with $\hmex=k$ is a $k$-core, all $k$-cores of
		size at most $70$ were listed via the $k$-abacus and their hook sets
		computed (a brute-force check over all partitions was also done for
		$n\le25$). The script \texttt{verify\_hmex.py}, supplied as an ancillary
		file, performs these checks. It also checks Lemma~\ref{lem:core} for
		$n\le20$, Proposition~\ref{prop:min} for $k\le9$, Example~\ref{ex:quot}
		and Lemma~\ref{lem:quot} for $n\le14$, $g\le4$, Lemma~\ref{lem:simcore}
		for all $U\subseteq\{2,\dots,6\}$ with $|U|\in\{2,3\}$ and $\gcd(U)=1$
		(partitions of size at most $25$),
		Example~\ref{ex:H34}, Theorem~\ref{thm:prime} for $p\le7$, $n\le70$,
		Example~\ref{ex:union} for $p\le11$, Corollary~\ref{cor:primechar} for
		$k\le9$, $n\le70$, Lemma~\ref{lem:count} for $d\le20$, and
		Theorem~\ref{thm:tail} for $d\le12$, $n\le3d+20$, including the failure
		of the equality at $n=3d+2$.
	\end{remark}
	
	\begin{cor}\label{cor:group}
		For every $k\ge1$,
		\[
		\sum_{n\ge0}H_k(n)q^n=\sum_{g\mid k}C_g(q)\,Q_{k,g}(q^g)
		\]
		with polynomials $Q_{k,g}\in\mathbb Z[q]$ and $Q_{k,k}=1$. In particular,
		$H_k(n)-c_k(n)$ is a finite integer linear combination of values
		$c_g(n-gm)$ with $g$ a proper divisor of $k$ and $m\ge0$.
	\end{cor}
	
	\begin{proof}
		Each $g_S$ in Theorem~\ref{thm:exact} divides $k$. If $S\ne\varnothing$,
		then $g_S\le\min S<k$, so $g_S=k$ only for $S=\varnothing$, and that term is
		$C_k(q)$. For every $S$, $P_{T_S/g_S}$ is a polynomial by
		Lemma~\ref{lem:simcore}, so $P_{T_S/g_S}(q^{g_S})^{g_S}$ is a polynomial in
		$q^{g_S}$. Collecting the terms with the same value $g=g_S$ gives the stated
		form, and comparing coefficients of $q^n$ gives the last assertion.
	\end{proof}
	
	\section{Primes}
	
	\begin{theorem}\label{thm:prime}
		Let $p$ be prime. Then $H_p(n)\leq c_p(n)$ for all $n\geq1$, with equality for all
		$n>N_p:=p(p-2)(p^2-1)/24$, and $H_p(N_p)<c_p(N_p)$. (For $n<N_p$ equality
		may or may not hold; e.g.\ for $p=5$ equality fails exactly for
		$n\in\{1,2,3,4,6,7,8,9,15\}$, including $n=N_5=15$.)
	\end{theorem}
	
	\begin{proof}
		For integers $s,t\ge1$, a partition is an \emph{$(s,t)$-core} if it is both an
		$s$-core and a $t$-core. Let
		\[
		\mathcal U_p:=\{\lambda:\ \lambda \text{ is a $(j,p)$-core for some } 1\le j<p\}
		\]
		be the set of $p$-cores that are also $j$-cores for some smaller $j$.
		
		\emph{Step 1: $c_p(n)-H_p(n)$ counts the elements of $\mathcal U_p$ of size $n$.}
		By Lemma~\ref{lem:core}, a partition has $\hmex=p$ if and only if it is a
		$p$-core and not a $j$-core for any $j<p$. Hence the $p$-cores of $n$ split into
		those with $\hmex=p$, counted by $H_p(n)$, and those in $\mathcal U_p$. In
		particular $H_p(n)\le c_p(n)$, and $H_p(n)=c_p(n)$ if and only if no element of
		$\mathcal U_p$ has size $n$.
		
		\emph{Step 2: the size of the elements of $\mathcal U_p$.} For $1\le j<p$ we have
		$\gcd(j,p)=1$ since $p$ is prime. For coprime $s,t$, Olsson and Stanton
		\cite[Theorem~4.1]{OS} proved that every $(s,t)$-core has size at most
		\[
		m_{s,t}:=\frac{(s^2-1)(t^2-1)}{24},
		\]
		and that there is an $(s,t)$-core $\kappa_{s,t}$ of size exactly $m_{s,t}$.
		Since $m_{j,p}$ increases with $j$, every element of $\mathcal U_p$ has size at
		most
		\[
		m_{p-1,p}=\frac{((p-1)^2-1)(p^2-1)}{24}=\frac{p(p-2)(p^2-1)}{24}=N_p .
		\]
		
		\emph{Step 3: conclusion.} By Steps 1 and 2, no element of $\mathcal U_p$ has
		size $n>N_p$, so $H_p(n)=c_p(n)$ for all $n>N_p$. On the other hand,
		$\kappa_{p-1,p}\in\mathcal U_p$ has size $N_p$, so $H_p(N_p)<c_p(N_p)$.
	\end{proof}
	
	\begin{ex}\label{ex:union}
		The union of all $(j,p)$-cores, $j<p$, has $1,2,17,192,29553$ elements for
		$p=2,3,5,7,11$, with largest size $0,1,15,70,495$.
	\end{ex}
	
	\begin{cor}\label{cor:primechar}
		Let $k\ge2$. Then $H_k(n)=c_k(n)$ for all sufficiently large $n$ if and only
		if $k$ is prime. More precisely, if $k$ has a divisor $d$ with $4\le d<k$, then
		$H_k(n)<c_k(n)$ for every $n\ge0$.
	\end{cor}
	
	\begin{proof}
		If $d\mid k$ with $1<d<k$, every $d$-core is a $k$-core (a hook length
		divisible by $k$ is divisible by $d$) and is not of $\hmex=k$, so
		$c_k(n)-H_k(n)\ge c_d(n)$. For $d\ge4$, $c_d(n)>0$ for all $n$ by
		Granville--Ono \cite[Theorem~1]{GO}. Every composite $k$ has such a $d$ unless
		$k\in\{4,6,9\}$, and there $d=2$ or $d=3$ is available. For these $d$ there
		are infinitely many $d$-cores: by Definition~\ref{def:quot}, distinct charge
		vectors $(c_0,\dots,c_{d-1})$ with $\sum_rc_r=0$ give distinct $d$-cores.
		Since each $n$ has only finitely many partitions, $c_d(n)>0$ for infinitely
		many $n$, so the inequality is strict for infinitely many $n$. The converse
		is Theorem~\ref{thm:prime}.
	\end{proof}
	
	\section{The top of the distribution}
	For every partition $\lambda$ of $n$, all hook lengths are at most
	$h_{1,1}\le n$, so $\hmex(\lambda)\le n+1$. By Proposition~\ref{prop:min}, the
	maximum value $n+1$ is attained by exactly two partitions of $n\ge2$, namely
	$(n)$ and $(1^n)$. In this section we look at the values just below this
	maximum: for $d\ge0$ we count the partitions of $n$ with
	$\hmex(\lambda)=n+1-d$, that is, the number $H_{n+1-d}(n)$. We show that for
	each fixed $d$ this number does not depend on $n$ once $n\ge3d+3$, that it then
	equals $2\,(p(d)-p(d-1))$, and that the bound $3d+3$ cannot be lowered. Here
	$p(m)$ denotes the number of partitions of $m$, and we put $p(-1)=0$ so that
	the formula also covers $d=0$.
	The equality of $p(d)-p(d-1)$ with the number of partitions of $d$ with no part
	equal to $1$ is classical (see, e.g., \cite{CHHK}); we include the short proof
	of the lemma for completeness.
	
	\begin{lemma}\label{lem:count}
		For every $d\ge0$, the number of partitions $\rho$ with $|\rho|+\rho_1=d$ is
		$p(d)-p(d-1)$, which is also the number of partitions of $d$ with no part
		equal to $1$. (Here $\rho_1=0$ if $\rho=\varnothing$.)
	\end{lemma}
	
	\begin{proof}
		For $d=0$ all three numbers equal $1$, the only partition involved being
		$\varnothing$. Let $d\ge1$. Adding a further part equal to
		$\rho_1$ to $\rho$ is a bijection from the partitions $\rho$ with
		$|\rho|+\rho_1=d$ onto the partitions of $d$ whose largest part occurs at
		least twice; the inverse removes one copy of the largest part. A partition of
		$d$ whose largest part occurs exactly once becomes a partition of $d-1$ when
		its largest part is decreased by $1$, and this is a bijection (the inverse
		increases the largest part by $1$, and sends $\varnothing$ to $(1)$). Hence
		the number in question is $p(d)-p(d-1)$. Finally, conjugation maps the
		partitions of $d$ whose largest part occurs at least twice onto the
		partitions of $d$ whose smallest part is at least $2$, that is, onto the
		partitions of $d$ with no part equal to $1$.
	\end{proof}
	
	\begin{theorem}\label{thm:tail}
		Let $d\ge0$ and $n\ge3d+3$. Then
		\[
		H_{n+1-d}(n)=2\,\bigl(p(d)-p(d-1)\bigr),
		\]
		that is, twice the number of partitions of $d$ with no part equal to $1$.
		Moreover, for $d\ge1$ the bound is sharp:
		$H_{2d+3}(3d+2)>2\,\bigl(p(d)-p(d-1)\bigr)$.
	\end{theorem}
	
	For example, for $d=2$ we have $p(2)-p(1)=1$, and the partitions of $n\ge9$ with
	$\hmex=n-1$ are $(n-1,1)$ and its conjugate $(2,1^{n-2})$: the hook set of
	$(n-1,1)$ is $\{1,\dots,n-2\}\cup\{n\}$. In the limit, the theorem says that
	\[
	\sum_{d\ge0}\Bigl(\lim_{n\to\infty}H_{n+1-d}(n)\Bigr)x^d
	=2\prod_{m\ge2}\frac{1}{1-x^m}=2+2x^2+2x^3+4x^4+4x^5+8x^6+8x^7+14x^8+\cdots.
	\]
	
	\begin{proof}
		\emph{Notation.} Let $\lambda\vdash n$ and write $a=\lambda_1-1$ (the arm of
		the cell $(1,1)$), $b=\lambda'_1-1$ (its leg), and
		$\mu=(\lambda_2-1,\lambda_3-1,\dots)$ (positive parts only) for the partition
		formed by the cells outside the first row and the first column. Put $e=|\mu|$,
		so that $n=a+b+1+e$ and $h_{1,1}=a+b+1=n-e$. Let $\rho=(\lambda_2,\lambda_3,\dots)$
		be $\lambda$ with its first row removed; then $|\rho|=b+e$,
		$\rho_1=\lambda_2=\mu_1+1$ if $\rho\ne\varnothing$, and $\ell(\rho)=b$.
		
		\emph{The hook lengths.} The hook lengths of $\lambda$ other than $h_{1,1}$ fall
		into three groups:
		\begin{itemize}
			\item[(H1)] the cells $(1,j)$ with $j>\lambda_2$ have hook lengths
			$\lambda_1-j+1$, which are exactly $1,2,\dots,a-\mu_1$;
			\item[(H2)] the $\mu_1$ cells $(1,j)$ with $2\le j\le\lambda_2$ have hook
			lengths $\lambda_1-j+\lambda'_j$, which lie between $a-\mu_1+2$ and
			$\lambda_1-2+\lambda'_2=a+\mu'_1$;
			\item[(H3)] every cell $(i,j)$ with $i\ge2$ has hook length at most
			$h_{2,1}=\lambda_2+\lambda'_1-2=\mu_1+b$.
		\end{itemize}
		
		\emph{Step 1.} Suppose $\hmex(\lambda)=n+1-d$. Since $n\ge3d+3$, we have
		$n-d\ge1$, so $n-d$ is a hook length; as $h_{1,1}$ is the largest hook length,
		$n-e=h_{1,1}\ge n-d$, i.e.\ $e\le d$. Since conjugation preserves hook lengths,
		we may assume $a\ge b$; we show that then $\lambda=(n-|\rho|,\rho)$ with
		$|\rho|+\rho_1=d$, and conversely.
		
		\emph{Step 2: the case $a\ge2\mu_1+b$.} Put $v=a-\mu_1+1$. By (H1),
		$1,\dots,v-1$ are hook lengths. The number $v$ is not in (H1) or (H2), it
		exceeds $\mu_1+b$ and hence is not in (H3), and $v<h_{1,1}$ unless
		$b=\mu_1=0$, i.e.\ $\lambda=(n)$. Hence $\hmex(\lambda)=v$ for
		$\lambda\ne(n)$, and then
		\[
		d=n+1-v=b+1+e+\mu_1=|\rho|+\rho_1 .
		\]
		For $\lambda=(n)$ we have $d=0=|\varnothing|$. Conversely, let $\rho$ be a
		partition with $|\rho|+\rho_1=d$ and put $\lambda=(n-|\rho|,\rho)$, which is a
		partition since $n-|\rho|\ge d\ge\rho_1$. Then $a=n-1-|\rho|$, $b=\ell(\rho)\le|\rho|$
		and $\mu_1\le\max(\rho_1-1,0)$, so $a\ge2\mu_1+b$ holds as soon as
		$n\ge2|\rho|+2\rho_1-1=2d-1$; by the computation above,
		$\hmex(\lambda)=n+1-d$.
		
		\emph{Step 3: the case $b\le a\le2\mu_1+b-1$ does not occur.} Suppose it does,
		so that $\mu_1\ge1$. The integers in
		\[
		J=\{\mu_1+b+1,\dots,n-d\}
		\]
		are hook lengths. They are not in (H3), and not in (H1) because
		$a-\mu_1\le\mu_1+b-1$. Hence $J\subseteq(\mathrm H2)\cup\{h_{1,1}\}$, and
		$h_{1,1}=n-e$ lies in $J$ only if $e=d$. We shall use the following facts:
		$\mu_1\le|\mu|=e\le d$; $\mu'_1\le b$, since the rows of $\mu$ are among the
		rows $2,\dots,b+1$ of $\lambda$; $\mu_1+\mu'_1\le e+1$, since the first row
		and the first column of $\mu$ contain $\mu_1+\mu'_1-1$ distinct cells; and
		$b\le a$. Recall also that $n=a+b+1+e$ and $|J|=n-d-\mu_1-b$.
		\begin{itemize}
			\item If $J=\varnothing$, then $n-d\le\mu_1+b$, that is,
			$a+1+e-d\le\mu_1$, so $a\le\mu_1+d-e-1$. Using $b\le a$,
			\[
			n=a+b+1+e\le2a+1+e\le2\mu_1+2d-e-1\le2d+e-1\le3d-1,
			\]
			where we used $2\mu_1\le2e$ and $e\le d$.
			\item If $J\ne\varnothing$ and $e<d$, then $h_{1,1}\notin J$, so
			$J\subseteq(\mathrm H2)$. Hence $|J|\le\mu_1$, which gives
			$a+1+e-d\le2\mu_1$, i.e.\ $a\le2\mu_1+d-e-1$; and
			$n-d=\max J\le a+\mu'_1$, which gives $b+1+e-d\le\mu'_1$, i.e.\
			$b\le\mu'_1+d-e-1$. Adding,
			\[
			n=a+b+1+e\le2\mu_1+\mu'_1+2d-e-1\le\mu_1+2d\le e+2d\le3d-1,
			\]
			where we used $\mu_1+\mu'_1\le e+1$, then $\mu_1\le e$, and finally
			$e\le d-1$.
			\item If $e=d$ and $J=\{n-d\}$, then $n-d=\mu_1+b+1$, that is,
			$a+1+e-d=\mu_1+1$, so $a=\mu_1$. Then $b\le a=\mu_1\le d$, and
			\[
			n=a+b+1+e\le\mu_1+\mu_1+1+d\le3d+1.
			\]
			\item If $e=d$ and $|J|\ge2$, then $J\setminus\{n-d\}\subseteq(\mathrm H2)$.
			Hence $|J|-1\le\mu_1$, which gives $a+e-d\le2\mu_1$, i.e.\ $a\le2\mu_1$;
			and $n-d-1=\max(J\setminus\{n-d\})\le a+\mu'_1$, which gives
			$b+e-d\le\mu'_1$, i.e.\ $b\le\mu'_1$. Adding,
			\[
			n=a+b+1+e\le2\mu_1+\mu'_1+1+d\le\mu_1+2d+2\le3d+2,
			\]
			where we used $\mu_1+\mu'_1\le e+1=d+1$ and then $\mu_1\le d$.
		\end{itemize}
		In every case $n\le3d+2$, a contradiction.
		
		\emph{Step 4: counting.} By Steps 2 and 3, the partitions of $n$ with
		$\hmex=n+1-d$ and $a\ge b$ are exactly the partitions $(n-|\rho|,\rho)$ with
		$|\rho|+\rho_1=d$. None of them has $a=b$: in Step 2, $a=b$ forces $\mu_1=0$,
		so $\lambda=(a+1,1^a)$ with $n=2a+1=2d-1<3d+3$. Hence the partitions with
		$a\le b$ are their conjugates, they are different from them, and
		Lemma~\ref{lem:count} gives $H_{n+1-d}(n)=2\,(p(d)-p(d-1))$.
		
		\emph{Sharpness.} Let $d\ge1$, $n=3d+2$ and $\kappa=(2d+1,d+1)$. Its hook
		lengths are $2d+2,2d+1,\dots,d+2$ and $d,\dots,1$ in the first row and
		$d+1,\dots,1$ in the second row, so its hook set is $\{1,\dots,2d+2\}$ and
		$\hmex(\kappa)=2d+3=n+1-d$. Here $a=2d$, $b=1$ and $\mu_1=d$, so $\kappa$ is
		not of the form in Step 2. Since the converse part of Step 2 needs only
		$n\ge2d-1$, all $2(p(d)-p(d-1))$ partitions found there still have
		$\hmex=n+1-d$, and $\kappa$ and its conjugate are two more.
	\end{proof}
	
	\begin{remark}
		The case $d=0$ of Theorem~\ref{thm:tail} is Proposition~\ref{prop:min}.
	\end{remark}
	
	\section{Conclusion}
	
	We introduced the hook mex $\hmex(\lambda)$, the smallest positive integer that
	is not a hook length of $\lambda$, and showed that it equals the smallest $t$ for
	which $\lambda$ is a $t$-core (Lemma~\ref{lem:core}). This places the statistic
	at the meeting point of two lines of work: the minimal excludant of partitions
	and the classical theory of $t$-cores.
	
	Our main result, Theorem~\ref{thm:exact}, gives the generating function of
	$H_k(n)$ for every $k$ as a finite signed sum of products of $g$-core generating
	functions and polynomials counting simultaneous cores. The proof rests on three
	ingredients: inclusion--exclusion over the smaller orders $j<k$, the
	$g$-quotient, which reduces conditions on hooks of length divisible by $g$ to
	conditions on the components of the quotient (Lemma~\ref{lem:quot}), and the
	description of simultaneous cores as down-sets of the poset of gaps of a
	numerical semigroup (Lemma~\ref{lem:simcore}).
	
	For a prime $p$, $H_p(n)$ equals $c_p(n)$ minus the number of partitions of $n$
	that are $(j,p)$-cores for at least one $j<p$; together with the Olsson--Stanton
	bound this
	yields $H_p(n)=c_p(n)$ for all $n>p(p-2)(p^2-1)/24$, with a sharp bound
	(Theorem~\ref{thm:prime}). Conversely, for composite $k$ the cores of proper
	divisors of $k$ force $H_k(n)<c_k(n)$ infinitely often, so the eventual equality
	$H_k(n)=c_k(n)$ characterises the primes (Corollary~\ref{cor:primechar}).
	
	At the other end of the range, the partitions with $\hmex$ close to its maximum
	$n+1$ are almost hooks, and an elementary analysis of their hook lengths shows
	that $H_{n+1-d}(n)$ equals twice the number of partitions of $d$ with no part
	equal to $1$ for all $n\ge3d+3$, with a sharp threshold
	(Theorem~\ref{thm:tail}). This extends Proposition~\ref{prop:min}, which is
	the case $d=0$.

\end{document}